\documentclass[11pt]{article}

\usepackage[a4paper,margin=1in]{geometry}
\usepackage{amsmath,amssymb,amsthm,mathtools}
\usepackage{mathrsfs}
\usepackage{enumitem}
\usepackage{microtype}
\usepackage{tikz}
\usepackage[hidelinks,pdfusetitle]{hyperref}
\usepackage[nameinlink,capitalize]{cleveref}

\newtheorem{theorem}{Theorem}[section]
\newtheorem{proposition}[theorem]{Proposition}
\newtheorem{lemma}[theorem]{Lemma}
\newtheorem{corollary}[theorem]{Corollary}
\theoremstyle{definition}

\newtheorem{example}[theorem]{Example}
\theoremstyle{remark}
\newtheorem{remark}[theorem]{Remark}

\newcommand{\coker}{\operatorname{coker}}

\newcommand{\C}{\mathbb C}
\newcommand{\A}{\mathbb A}
\DeclareMathOperator{\Def}{Def}
\DeclareMathOperator{\Ext}{Ext}
\DeclareMathOperator{\Fitt}{Fitt}

\title{Legal Payoff Deformations of a Marked Equilibrium Cover}
\author{Hangkun Hu}
\date{}

\begin{document}
\maketitle

\begin{abstract}
Which changes at a collision of equilibria can a specified player induce
by making a payoff depend on a downstream action? At an interior
binary-action equilibrium with marked local cover \(u=v^m,\ u^d=0\),
we compute the first-order payoff directions transverse to the cover
by a conormal formula for regular triangular presentations. In a
seven-player game, changing the recipient of a linear feedback term
changes the normal rank from two to one. Both five-parameter slices
realize all nearby configurations of six distinct real equilibrium
coordinates up to translation. On centered sextic coefficients the
local inverse is analytic for one recipient and involves a cube root
for the other. Varying one additional forward payoff coefficient gives
a product of two parameters in the missing direction. Across reference
payoffs with fixed graph, monomial supports and marked cover, jets
of the player coordinates determine the rank for product closing rows.
For coordinates \(u/(1+\lambda_i u)\), the multiplicities of the
\(\lambda_i\) determine the least feedback degree needed for versality.
In a ten-player family two residue blocks lose rank together on the
small diagonal, giving a square-zero thickening of a Vandermonde
arrangement.
\end{abstract}


\section{Introduction}\label{sec:introduction}

Consider two groups of players. The upstream players' payoffs depend
only on actions within their group. One can therefore solve their
indifference equations first and then find the downstream equilibria
conditional on each upstream solution. Suppose that several solutions
coalesce at a totally mixed equilibrium. If an upstream player can now
condition a payoff difference on a downstream action, which changes in
the local equilibrium branches become possible? In particular, does
it matter \emph{which player} receives the new payoff term?

\begin{figure}[htbp]
\centering
\begin{tikzpicture}[
  player/.style={draw=black!55,rounded corners=2pt,fill=white,
                 minimum width=1.85cm,minimum height=.52cm,font=\small},
  base/.style={->,>=stealth,semithick}, feedback/.style={base,blue!65!black,thick},
  choice/.style={feedback,dashed},
  term/.style={fill=white,inner sep=2pt,font=\small}]
  \node[font=\small\bfseries] at (0,3.1) {Upstream};
  \node[font=\small\bfseries] at (7.7,3.1) {Downstream};
  \node[player] (u0) at (0,2.35) {\(u_0\quad F\)};
  \node[player] (u2) at (0,1.40) {\(u_2\quad C_1\)};
  \node[player] (u1) at (0,.45)  {\(u_1\quad C_3\)};
  \node[player] (u3) at (0,-.50) {\(u_3\quad C_2\)};
  \node[player] (v0) at (7.7,2.35) {\(v_0\quad H\)};
  \node[player] (v1) at (7.7,1.05) {\(v_1\quad V_2\)};
  \node[player] (v2) at (7.7,-.50) {\(v_2\quad V_1\)};
  \draw[base] (u0.east) -- node[term,above] {reference input \(u_0\)} (v0.west);
  \draw[feedback] (v1.north west) -- node[term,pos=.62] {\(b v_1\)} (u0.south east);
  \draw[choice] (v1.west) -- node[term,pos=.68] {\(s v_1\)} (u2.east);
  \draw[choice] (v1.south west) -- node[term,pos=.64] {\(s v_1\)} (u1.east);
\end{tikzpicture}
\caption{Cross-block payoff dependencies in the seven-player game.
Each box names a player and its indifference equation. An arrow runs
from the player whose action enters a payoff to the owner of that payoff.
Both slices add \(b v_1\) to \(F\) and use exactly one dashed arrow
for the second term \(s v_1\). Within-block equations are given in
\eqref{eq:owned}.}
\label{fig:feedback-recipients}
\end{figure}
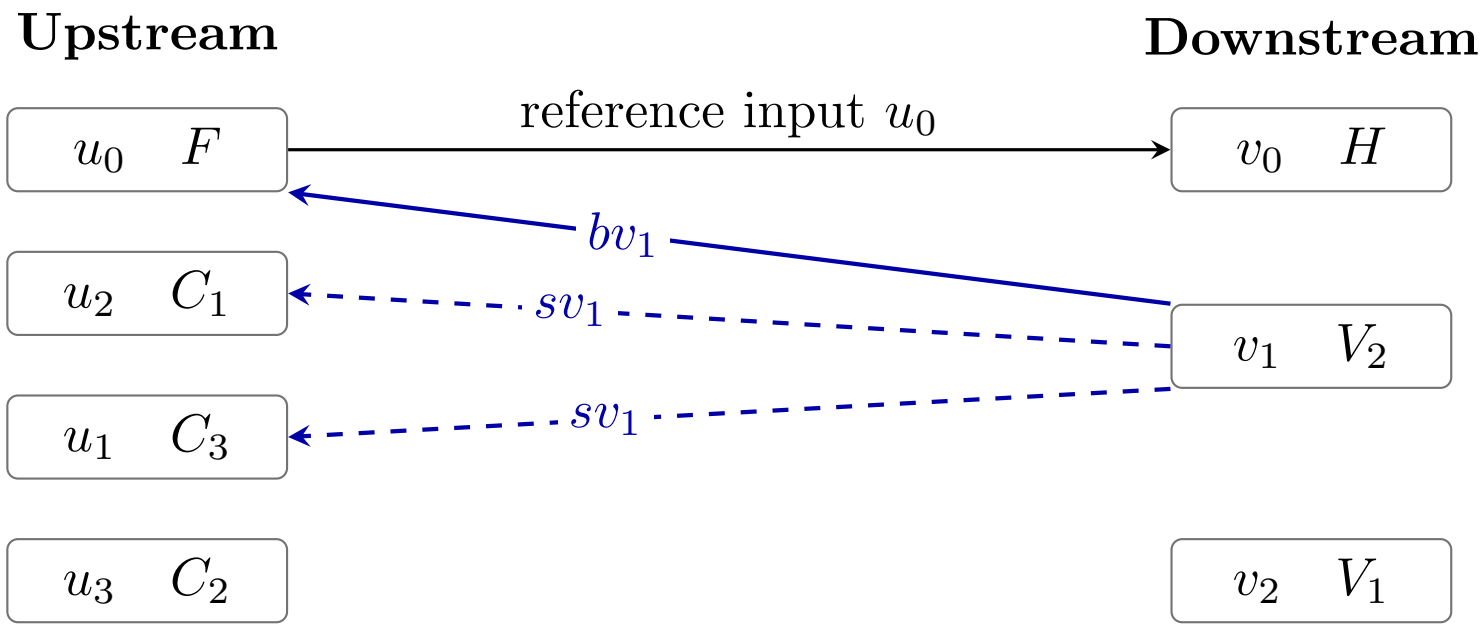

In the seven-player game of Proposition~\ref{prop:strict-copy-gain},
two upstream players can each receive a linear term in the same
downstream player's mixing probability. Fix the first recipient and
give each term its own adjustable coefficient. With one choice of the
second recipient, the two coefficients generate two independent
first-order directions transverse to the two-stage structure. With
another choice, they generate one. Both comparisons start at the
same game and allow the same number and degree of feedback terms.
Both choices realize every nearby configuration of six
distinct real mixing probabilities up to a common translation. If
one prescribes their third centered sum, the necessary feedback
coefficient on the specified five-parameter slice depends analytically
on that sum for the first choice and through a cube root for the
second (Corollary~\ref{cor:real-configurations}). Keeping the second
recipient and freeing one upstream payoff coefficient changes the
cubic to a product of two parameters, with the same differential
rank at the reference game (Proposition~\ref{prop:payoff-germs}).
Figure~\ref{fig:feedback-recipients} identifies the players in this comparison.

The two stages give a natural marking at the collision. In the class
studied here, eliminating the regular equations leaves the upstream
relation \(u^d=0\) and the conditional downstream relation \(v^m=u\).
The inclusion
\[
 B_0=\C[u]/(u^d)\lhook\joinrel\longrightarrow A_0=\C[v]/(v^{dm}),
 \qquad u\longmapsto v^m,
\]
records which local functions come from upstream. We measure a
first-order change of the total equilibrium algebra modulo changes
that still admit this marked intermediate algebra. The resulting
normal space has dimension \((d-1)(m-1)\). Each player's allowed
payoff terms enter that player's own indifference equation. We use
those equations before elimination to compute which normal directions
the terms reach.

\paragraph{How a payoff change reaches the normal space.}
Write the regular upstream equations as \(C(u,x)=0\), their solution
as \(x=z(u)\), and the remaining upstream payoff difference as \(F(x)\).
A change in \(F\) acts directly. A change in \(C_i\) first moves the
solution \(z(u)\), so its effect depends on the derivative of \(F\)
along that displacement. Implicit differentiation on this branch gives
the weight of each player's equation in \(\C[u]/(u^{d-1})\)
(Theorem~\ref{thm:conormal}). Applying these weights to the monomials
each player may change explains the two ranks in the seven-player game.
Proposition~\ref{prop:triangular} gives the elimination hypotheses for
regular triangular downstream systems.

\paragraph{What can change with the graph and supports fixed?}
For a product closing row, Theorem~\ref{thm:jet-span} reduces the rank
calculation to the span of products of the player coordinates \(z_i(u)\)
truncated modulo \(u^{d-1}\). Take \(z_i=u/(1+\lambda_i u)\) with all
\(\lambda_i\ne0\). Changing these coefficients preserves the graph,
monomial supports and marked cover. If \(d\ge3\) and \(m-1\) downstream
coordinates are visible, the least degree of new feedback needed for
versality is \(d+m-3\) when all coefficients agree and \(m\) when at
least \(d-2\) are distinct (Theorem~\ref{thm:strata}). With \(d=5\),
\(m=3\) and degree at most three, the same budget misses zero, one or
three normal directions as the coefficients take at least three, exactly
two or one distinct value. The two residue blocks of the payoff map
give a square-zero thickening of a Vandermonde arrangement along the
small diagonal (Proposition~\ref{prop:thickening}).

\paragraph{Relation to earlier work.}
Graphical games encode which opponents enter each player's local payoff
table \cite{KearnsLittmanSingh}, and directed hypergraphs can further
encode additive separability of a payoff across groups of opponents
\cite{Arditti}. Such restrictions enter the generic complex equilibrium
count through the support of the indifference equations
\cite{HuWangWang2026Degree}. In a degenerating network game, several
branches can have both the same valuation and the same leading
coefficient \cite{HuWangWang2026Degeneration}. Here the question is
which perturbations of a collision a specified set of players can
induce.

McKelvey and McLennan determine the maximal number of regular
totally mixed equilibria for given strategy sets \cite{McKelveyMcLennan}.
Datta realizes real algebraic varieties by totally mixed equilibria
\cite{Datta}. Eshoa and Zomorrodi optimize payoff changes to select
prescribed pure-strategy equilibria \cite{EshoaZomorrodi}. Here the
target is a configuration of one player's mixing probabilities near a
fixed collision. Proposition~\ref{prop:payoff-germs} computes the
payoff changes needed to attain a prescribed centered coefficient.

For network differential equations, Gandhi et al.\ give the
two-stage quadratic steady-state normal form and its two-parameter
unfolding, corresponding here to \(d=m=2\)
\cite[Theorems~5.3 and~5.6]{Gandhi}. Von der Gracht, Nijholt and
Rink compute the growth of steady-state branches as a bifurcation
parameter varies \cite{GrachtNijholtRink}. The cube root in
Corollary~\ref{cor:real-configurations} arises in the inverse
direction, when the equilibrium configuration is prescribed.

For balanced formats the Nash discriminant detects games whose
equilibrium scheme is nonreduced or has a positive-dimensional
component \cite{APS}. Related work describes discriminant components
for systems with fixed supports \cite{Pokidkin} and for equilibrium
equations \cite{NeuhausPortakalSodomacoTung2026}, as well as payoff
loci defined by conditions on equilibria \cite{SodomacoWeigert2026}.
Damon's versality discriminant records infinitesimal instability
over points in the target of a map germ \cite{Damon}.
In Section~\ref{sec:strata}, the reference payoffs share one nonreduced
local equilibrium algebra. The Fitting scheme marks where the map
from allowed payoff terms to its normal space drops rank.

\section{The marked cover and its normal deformation space}
\label{sec:cover-deformations}
The problem is local at a totally mixed binary-action equilibrium.
Fix $d,m\geq2$, put $D=dm$, and mark the inclusion
\begin{equation}\label{eq:central}
i_0:B_0=\C[u]/(u^d)\lhook\joinrel\longrightarrow
A_0=\C[u,v]/(u^d,v^m-u)\cong\C[v]/(v^D),
\qquad u=v^m.
\end{equation}
The normal module is the quotient of the total algebra's tangent space
by the directions that lift to the cover.

The hypersurface tangent space is $T^1(A_0)=\C[v]/(v^{D-1})$.
We use the centered-monic coefficient hull
\begin{equation}\label{eq:base}
B_D=\A^{D-1},\qquad P(v)=v^D+\sum_{i=0}^{D-2}c_i v^i.
\end{equation}
The coefficients describe a relation in a chosen generator. Coordinate
changes in the normalization are $T$-algebra isomorphisms reducing to
the identity on the marked special fiber.

\subsection{Deforming the marked finite-cover tower}
For a local Artinian $\C$-algebra $T$ with residue field
$\C$, let $\Def(i_0)(T)$ consist of isomorphism classes of
diagrams $B\hookrightarrow A$ with $B$ finite flat of rank $d$
over $T$ and $A$ finite flat of rank $m$ over $B$, together with
special-fiber identifications with $i_0$. An isomorphism is
$T$-linear, commutes with the inclusion, and induces the identity
under these two identifications.
Forgetting $B$ gives a natural transformation to $\Def(A_0)$.
The ranks imply freeness because the Artinian base and its finite
local deformations are local.
Set $S=\A^{d+m-2}$ and
\begin{equation}\label{eq:fg}
f(u)=u^d+\sum_{j=0}^{d-2}a_j u^j,\qquad
g(v)=v^m+\sum_{r=0}^{m-2}b_r v^r.
\end{equation}

\begin{lemma}\label{lem:right}
Let $(T,\mathfrak n)$ be a complete Noetherian local $\C$-algebra.
If $\psi(v)\in T[[v]]$ reduces to $v^m$, then an invertible coordinate
$\phi(w)\equiv w\pmod{\mathfrak n}$ makes $\psi(\phi(w))$ a centered
monic degree-$m$ polynomial with lower coefficients in $\mathfrak n$.
\end{lemma}
\begin{proof}
Induct on parameter order. At order $k$, split the residual as
$E=E_{\rm low}+w^{m-1}K$, where $\deg E_{\rm low}\leq m-2$ and
the coefficients lie in $\mathfrak n^k/\mathfrak n^{k+1}$.
Add $E_{\rm low}$ to the polynomial coefficients and subtract $K/m$
from the coordinate. Its central derivative $mw^{m-1}$ cancels the
remaining residual at this order. Completeness gives the limits;
a coordinate equal to $w$ modulo $\mathfrak n$ is invertible in the
complete maximal-ideal topology, even with a constant in $\mathfrak n$.
The substitutions converge in the $(\mathfrak n,w)$-adic topology.
The construction fixes an already centered monic polynomial.
\end{proof}

\begin{theorem}\label{thm:hull}
Put $R=\C[[\mathbf a,\mathbf b]]$.
The family $B=R[u]/f(u)\hookrightarrow A=B[v]/(g(v)-u)$
over $\widehat S_0$ is a hull of $\Def(i_0)$: it is formally versal
with bijective tangent map. In particular $\Def(i_0)$ is unobstructed
with tangent dimension $d+m-2$.
\end{theorem}
\begin{proof}
Lift the marked generators $u,v$. Nakayama and freeness make the powers
of $u$ a $T$-basis of $B$, giving a monic $f$ of degree $d$, which is
centered by translation. The powers $1,v,\ldots,v^{m-1}$ are a $B$-basis
of $A$. Their monic relation $H(u,v)$ has coefficients represented by
degree-$<d$ polynomials in $u$ and reduces exactly to $v^m-u$.
Thus $H_u$ is a unit; the formal implicit-function theorem gives
$u=\psi(v)$. Lemma~\ref{lem:right} yields $g(w)-u$, preserving the
intermediate algebra. Every diagram is therefore a pullback.

The preceding normalization represents each object. To prove the
compatible lifting property, take a small extension $T'\to T$ with
kernel $I$ annihilated by its maximal ideal, and a diagram lifting a
specified normalized one over $T$. Lift those specified generators.
The centering translation is in $I$, so its monic relation lifts the
specified $f$, and the implicit series $\psi'$
reduces to the specified $g$. For any coefficient lift $g_{\rm lift}$,
split $\psi'-g_{\rm lift}=E_{\rm low}+v^{m-1}K$ in $I[[v]]$.
The correction $\phi(v)=v-K/m$ gives $g_{\rm lift}+E_{\rm low}$:
the old lower coefficients annihilate $I$, and $I^2=0$.
The resulting coefficient lift and isomorphism preserve the specified
reduction. Artinian surjections factor into small extensions.

The normalized tangent parameters map into $T^1(A_0)$ as the distinct powers
\begin{equation}\label{eq:old-tangent}
v^{mj}\ (0\leq j\leq d-2),\qquad
d v^{D-m+r}\ (0\leq r\leq m-2).
\end{equation}
They are independent. Since every tower tangent is represented, its
tangent map is bijective, proving the hull assertion in the standard
sense of Schlessinger \cite{Schlessinger1968}. The power-series hull also
proves unobstructedness.
\end{proof}

\begin{proposition}\label{prop:obstruction}
The forgetful differential fits into a canonical exact sequence
\[
0\longrightarrow T\Def(i_0)\longrightarrow T^1(A_0)
\longrightarrow N_{i_0}\longrightarrow0,\qquad
N_{i_0}=(A_0/B_0)\otimes_{B_0}T^1(B_0).
\]
Thus $\dim N_{i_0}=(d-1)(m-1)$. Its explicit $\C$-basis is
\begin{equation}\label{eq:normal-tangent}
u^jv^r=v^{mj+r},\qquad0\leq j\leq d-2,\quad1\leq r\leq m-1.
\end{equation}
A first-order deformation of $A_0$ extends to the marked flat tower
if and only if its class in $N_{i_0}$ vanishes.
\end{proposition}
\begin{proof}
Using the cotangent complex for first-order algebra extensions
\cite{LichtenbaumSchlessinger}, the two hypersurface presentations give
\[
T^1(B_0)=B_0/(u^{d-1}),\qquad
E=\Ext^1_{B_0}(L_{B_0/\C},A_0)=A_0/(v^{D-m}).
\]
Restriction $\rho:T^1(A_0)\to E$ is quotient projection: the cotangent
map sends $du$ to $mv^{m-1}dv$ and the relation $u^d$ to $v^D$.
Coefficient change $i_*:T^1(B_0)\to E$ injects $u^j\mapsto v^{mj}$.
The ring-map lifting criterion \cite[Lemma 91.2.5]{StacksProject} says that
the two first-order algebra classes must agree in $E$. Explicitly, for
centered $p,q$ of degrees at most $D-2,d-2$,
$A_\epsilon=\C[\epsilon,v]/(\epsilon^2,v^D+\epsilon p(v))$ and
$B_\epsilon=\C[\epsilon,u]/(\epsilon^2,u^d+\epsilon q(u))$, a lift
$u\mapsto v^m+\epsilon h(v)$ exists exactly when
\[
p(v)=q(v^m)+dv^{D-m}h(v)\quad\text{in }A_0.
\]
Such a map is relatively free: the lifted central basis gives a
surjection $B_\epsilon^m\to A_\epsilon$ between free
$\C[\epsilon]/(\epsilon^2)$-modules of equal rank, hence an isomorphism.
The liftable classes are precisely the span \eqref{eq:old-tangent}.
Finally $E=A_0\otimes_{B_0}T^1(B_0)$ and $A_0/B_0$ is $B_0$-free
on $v,\ldots,v^{m-1}$. Tensoring the quotient sequence gives
$\operatorname{coker}(i_*)=N_{i_0}$, proving the assertion and its basis.
\end{proof}

Over $\C[t]/t^3$, the points $a_0=t$ and $a_0=t-Dt^2$, with all other
coefficients zero, give isomorphic towers via $u\mapsto(1+t)^m u'$ and
$v\mapsto(1+t)v'$.

\section{A cyclically owned network and its payoff directions}
\label{sec:payoff-realization}
\subsection{Player ownership and the central fiber}
Use centered coordinates $u_0,\ldots,u_d,v_0,\ldots,v_m$ for binary
players, with mixed probabilities $1/2+u_i$ and $1/2+v_r$.
Let $\sigma_s=(1\ 2\ \cdots\ s)$.
For a one-variable polynomial $h(z)=\sum h_jz^j$ of degree at most $s$,
write
\[
\widetilde h(z_1,\ldots,z_s)
=\sum_{j=0}^s h_j\prod_{i=1}^jz_i,
\]
with empty product one. Its restriction to the diagonal is $h(z)$.
Our normalized rows and their owners are
\begin{equation}\label{eq:owned}
\begin{array}{c|c}
\text{row}&\text{owner}\\ \hline
u_i-u_0\quad(1\leq i\leq d)&u_{\sigma_d(i)}\\
\widetilde f(u_1,\ldots,u_d)&u_0\\
v_r-v_0\quad(1\leq r\leq m)&v_{\sigma_m(r)}\\
\widetilde g(v_1,\ldots,v_m)-u_0&v_0.
\end{array}
\end{equation}
Each row is multiaffine and omits its owner's variable, since both cycles
have no fixed point. Prescribing a row's values at the pure opponent
profiles realizes it as a binary payoff difference by multilinear
interpolation.

The ownership graph has two SCCs $U\to V$. In each block the copy rows
give paths from coordinate zero to every copy, and the leading closing
product gives arrows back to coordinate zero. The downstream closing row
reads $u_0$, and no upstream row reads a downstream variable.
The $d+m+2$ rows are the complete defining list. Eliminating the copies
gives equality of ideals with the presentation
\begin{equation}\label{eq:tower}
f(u)=0,\quad g(v)-u=0,\qquad
\C[\mathbf a,\mathbf b,u,v]/(f(u),g(v)-u)
\cong\C[\mathbf a,\mathbf b,v]/(f(g(v))).
\end{equation}
This is finite free of rank $D$. At $\mathbf a=\mathbf b=0$ all player
coordinates are zero, so the collision in \eqref{eq:central} is an
isolated equilibrium at the probability center.

\subsection{Complete opponent neighborhoods}
Let $\mathcal P_{\rm full}$ allow all squarefree monomials on each
row's entire allowed neighborhood: $\{u_i,u_0\}$ for an upstream copy,
$\{u_1,\ldots,u_d\}$ for its closing row, $\{v_r,v_0\}$ for a
downstream copy, and $\{u_0,v_1,\ldots,v_m\}$ for its closing row.
This is the complete payoff-difference space for these neighborhoods,
including bilinear copies and all downstream joint terms; common-payoff
directions in raw payoff tables are redundant.

\begin{theorem}\label{thm:full}
The completed local equilibrium family at the interior reference game over
$\widehat{\mathcal P}_{\rm full,p_*}$ is a pullback of
\eqref{eq:tower} along a formally smooth map to $\widehat S_0$
with the normalized slice as a section. Over its complete payoff base
$T$, it contains a tower
\[
B=T[u]/(f(u))\ \lhook\joinrel\longrightarrow
A=B[w]/(g(w)-u),
\]
where $B$ is free of rank $d$ over $T$ and $A$ is free of rank $m$
over $B$. Its abstract-algebra Kodaira--Spencer image has dimension
$d+m-2$, hence deficit $(d-1)(m-1)$.
\end{theorem}
\begin{proof}
A full upstream copy row is
$A_i u_i+B_i u_0+C_i+D_i u_i u_0$.
The coefficient $A_i+D_i u_0$ is a formal unit at the reference point,
so it solves $u_i$ as a series in $u_0$; downstream copies solve similarly.
Elimination over the complete payoff coefficient ring gives the
remaining ideal $(F(u),H(u,v))$, reducing to
$(u^d,v^m-u)$. Formal Weierstrass preparation and translation center
$F$ as a monic $f$ of degree $d$. Since $H_u$ has central value $-1$,
the formal implicit-function theorem replaces $H$ by a unit times
$u-\psi(v)$, with $\psi_0=v^m$.
Lemma~\ref{lem:right} gives $g(w)-u$ over the same base.
These operations fix the normalized \(f,g\) payoff slice. The completed
payoff base is \(T=\C[[\mathbf a^{\rm raw},\mathbf b^{\rm raw},
\mathbf t]]\), where the first two blocks are the coefficients used
on that slice and \(\mathbf t\) lists every other independent row
coefficient. Let \(\Phi=(\widehat{\mathbf a},\widehat{\mathbf b})\)
be the normalized coefficient map. Since
\(\Phi(\mathbf a^{\rm raw},\mathbf b^{\rm raw},0)
=(\mathbf a^{\rm raw},\mathbf b^{\rm raw})\), the formal map
\((\mathbf a^{\rm raw},\mathbf b^{\rm raw},\mathbf t)
\mapsto(\Phi,\mathbf t)\) has block-triangular Jacobian with
identity diagonal at the origin. The formal inverse-function theorem
therefore gives
\(T\cong\C[[\widehat{\mathbf a},\widehat{\mathbf b},
t_1,\ldots,t_N]]\). In these coordinates the coefficient map is
projection, hence formally smooth.
The two monic equations give the asserted free bases and
the injective intermediate algebra. Differentiating $f(g(w))$ gives
the $d+m-2$ independent powers in \eqref{eq:old-tangent}.
\end{proof}

The eliminations and coordinate changes identify complete local
algebras over the payoff base and respect the central marking.

\subsection{The parameter image and its transverse directions}
Introduce the affine space $\Theta$ with coordinates
$\theta_{jr}$, $0\leq j\leq d-2$, $1\leq r\leq m-1$, and put
\begin{equation}\label{eq:feedback}
F_{\mathbf a,\mathbf b,\boldsymbol\theta}(v)
=f(g(v))+\sum_{j=0}^{d-2}\sum_{r=1}^{m-1}
\theta_{jr}g(v)^jv^r.
\end{equation}
The corresponding payoff feedback is added only to the upstream closing
row:
\[
\sum_{j,r}\theta_{jr}
\left(\prod_{i=1}^{j}u_i\right)
\left(\prod_{s=1}^{r}v_s\right).
\]
Every term is multiaffine, omits $u_0$ and uses existing players.
The enlarged allowed ownership graph is strongly connected.
At $\boldsymbol\theta=0$ the realized equations retain the original
feedforward graph.

\begin{proposition}\label{thm:main}
The coefficient map $\Psi:S\times\Theta\to B_D$ in \eqref{eq:feedback}
is a polynomial isomorphism. Its legal payoff family is globally finite
free of rank $D$ and formally miniversal at the central collision.
The chosen composition slice $\theta=0$ is smooth of codimension
$(d-1)(m-1)$; its transverse parameters realize the basis
\eqref{eq:normal-tangent}, attaining the lower bound on extra independent
tangent parameters.
\end{proposition}
\begin{proof}
For a centered monic $P$ of degree $D$, write
$g(v)=v^m+\sum_{r=0}^{m-2}b_rv^r$. For $s=2,\ldots,m$, compare the
coefficient of $v^{D-s}$ in $P$ and $g^d$. It has the form
$d b_{m-s}$ plus a polynomial in the already determined
$b_{m-2},\ldots,b_{m-s+1}$. This triangular recursion uniquely
recovers $g$, matching every coefficient through $v^{D-m}$;
$v^{D-1}$ vanishes on both sides. Hence
$\deg(P-g^d)<D-m$. Monic $g$-adic division then
gives $P-g^d=\sum_{j=0}^{d-2}h_j(v)g(v)^j$, $\deg h_j<m$.
Writing $h_j=a_j+\sum_{r=1}^{m-1}\theta_{jr}v^r$ constructs the
polynomial inverse. This is classical approximate-root theory
\cite{Popescu2003,GathenMatera}.

The realized polynomial is centered monic of degree $D$, so its powers
below $D$ give the global free basis. A lifted generator of any finite
flat deformation of $A_0$ gives a monic relation by Nakayama; translation
centers it. Across a small extension of an already centered presentation,
the translation is in the kernel, proving compatible versality.
The centered-coefficient tangent map is bijective onto $T^1(A_0)$.
The isomorphism $\Psi$ makes the chosen slice a coordinate subspace;
its transverse tangent classes are \eqref{eq:normal-tangent}.
Each additional parameter supplies at most one class, proving the bound.
\end{proof}

\subsubsection{Feedback with a specified visibility and order bound}
Let $Q$ be the complete set of downstream player coordinates visible
to the upstream closing row, with $|Q|=q$. Start with
$\mathcal P_{\rm full}$. In the upstream closing row allow all
independent squarefree monomials whose downstream factors form a
nonempty subset of $Q$ and whose total opponent degree is at most $R$.
The bound $R$ applies to the added feedback. The forward row spaces
are retained, and the other rows may use arbitrary independently
parameterized squarefree terms in their opponents.
The enlarged family is interpreted in its completed local chart.

\begin{proposition}\label{prop:rows}
At the cloned reference game, every payoff perturbation in a row other
than the upstream closing row has zero class in $N_{i_0}$, even if it
reads arbitrary opponents. Thus feedback in those rows cannot reduce
the closing-row requirements for local versality.
\end{proposition}
\begin{proof}
In the raw Jacobian cokernel let $e_F,e_H$ denote the two closing-row
classes. The copy-column and coordinate-zero relations give
\[
e_{U_i}=-v^{D-m}e_F,\qquad e_H=dv^{D-m}e_F,\qquad
e_{V_r}=-dv^{D-1}e_F=0.
\]
The last column gives $Dv^{D-1}e_F=0$. Copy elimination identifies
the cokernel with $T^1(A_0)$ generated by $e_F$.
Every non-$F$ row multiple lies in the tail killed by
$T^1(A_0)\to N_{i_0}$, regardless of its polynomial coefficient.
\end{proof}

\begin{corollary}
\label{cor:bounded}
At the central collision its Kodaira--Spencer image has dimension
\[
d+m-2+\#\{(j,r):0\leq j\leq d-2,\ 1\leq r\leq m-1,
                 \ r\leq q,\ j+r\leq R\}.
\]
It is locally versal exactly when $q\geq m-1$ and $R\geq d+m-3$.
If instead one degree bound truncates every row space while retaining
the reference payoff, the required bound is $\max\{d,m,d+m-3\}$.
\end{corollary}
\begin{proof}
At the central algebra, $u_i=v^m$ and every downstream coordinate is $v$.
A squarefree feedback monomial using $k$ upstream and $\ell$ downstream
coordinates maps to $v^{mk+\ell}$ in $T^1(A_0)$.
For a missing exponent $e=mj+r$ in \eqref{eq:normal-tangent}, all
representations $e=mk+\ell$ with $\ell\geq1$ satisfy
\[
\ell=r+m(j-k),\quad k\leq j,\qquad
k+\ell=j+r+(m-1)(j-k).
\]
Hence the minimum required number of downstream coordinates is $r$ and
the minimum opponent order is $j+r$, both attained at $k=j$.
This proves the rank formula. Proposition~\ref{prop:rows} accounts for
arbitrary additional feedback in all other rows; the old $f,g$ slice
supplies the kernel of the normal quotient. Necessity follows from
tangent surjectivity.
If the two bounds hold, choose $m-1$ downstream coordinates in $Q$ and use
the feedback of Proposition~\ref{thm:main}; the chosen coordinates can be used
in its products because their diagonal values coincide. This subfamily is miniversal,
and gives sufficiency for the full enlargement.

The $d+m+1$ non-$F$ reference rows have a unit Jacobian minor in all
coordinates except $v_0$. Formal implicit elimination still applies
with arbitrary other-row feedback. The remaining
one-variable series reduces to $v^D$; formal Weierstrass preparation
gives a monic degree-$D$ quotient and its free basis.
\end{proof}

\begin{remark}
The closing-row term \(\eta u^d v\) is realized by
\(\eta u_1\cdots u_d v_1\). It gives \(v^D(1+\eta v)=0\) after
elimination. At \(\eta=1\) a simple zero at \(v=-1\) raises the
affine length to \(D+1\). The completed local algebra at \(v=0\)
has length \(D\).
\end{remark}

\begin{example}\label{ex:copyfeedback}
Replace only $u_1-u_0$ by $u_1-u_0+tv_1$, retaining owner $u_2$.
This legal feedback merges the two ownership SCCs for $t\neq0$ and gives
\[
A_t=\C[[t]][v]/(v^D-tv^{D-m+1}).
\]
Its first-order normal class is zero by Proposition~\ref{prop:rows},
but the whole family admits no finite free rank-$m$ extension of a
rank-$d$ intermediate algebra. Over the geometric generic field its
local lengths are $L=D-m+1>m$ and $m-1$ simple factors. A simple factor,
being an idempotent summand of a free module over the intermediate
algebra, must lie over a length-one component. The entire summand above
that component would have length $m$: it cannot contain the length-$L$
factor, and all simple factors together have length $m-1$.
This contradiction excludes any such tower over the family.
\end{example}

\section{The conormal payoff map and marked-player jets}
\label{sec:marked-jets}

\subsection{The conormal formula}
Let \(u=u_0\), \(x=(u_1,\ldots,u_d)\), and take any legal
multiaffine copy rows \(C_i(u,x)\) in the upstream variables with
invertible \(x\)-Jacobian at the origin. Assume their
formal solution is \(x=z(u)\) with
\(z_i(u)=c_i u+O(u^2)\), \(c_i\ne0\). Let
\(\Gamma\subset\operatorname{Spf}\C[[u,x]]\) be the smooth formal
copy branch cut out by \(C_1,\ldots,C_d\), so that \(x=z(u)\).
Retain the cloned downstream block of Section~\ref{sec:payoff-realization}.
Let \(F(x)\), owned by \(u_0\), be any legal
multiaffine upstream closing row satisfying
\(F(z(u))=u^d h(u)\) with \(h(0)\ne0\). Thus the central marked
cover is still \eqref{eq:central}. Put
\(K=\C[[u]]/(u^{d-1})\), and let \(I_K\) be the ideal of the
base-changed branch in \(K[[x]]\). Since \(F|_\Gamma=0\) over \(K\),
the class \cite[Tag 01R1]{StacksProject}
\[
\eta_F=[F]\in I_K/I_K^2
\]
is a well-defined relative conormal symbol. If
\(J(u)=(\partial C_i/\partial x_j)_{ij}|_\Gamma\), then
\begin{equation}\label{eq:conormal-symbol}
\eta_F=\sum_{i=1}^d\lambda_i[C_i],\qquad
(\lambda_1,\ldots,\lambda_d)
=\nabla_xF(z(u))J(u)^{-1}\pmod{u^{d-1}}.
\end{equation}
This class is intrinsic to \(F\) and the embedded branch. Its
coordinates in the displayed basis record the choice of player equations.

\begin{theorem}
\label{thm:conormal}
Let \(\delta F,\delta C_i\) be arbitrary legal first-order row
variations, possibly involving downstream opponents. Evaluate them on
\(x=z(u)\) and \(v_0=\cdots=v_m=v\), and reduce using \(u=v^m\).
Write
\(\pi_+:\bigoplus_{r=0}^{m-1}Kv^r\to
N_{i_0}=\bigoplus_{r=1}^{m-1}Kv^r\)
for projection onto the positive residues. Their cover-normal class is
\begin{equation}\label{eq:conormal-payoff-map}
\pi_+\!\left(h(u)^{-1}\left[
\delta F-\sum_{i=1}^d\lambda_i\delta C_i
\right]_{\Gamma}\right).
\end{equation}
Variations of the downstream copy rows and closing row have zero
cover-normal class. If every upstream copy row may acquire the legal
feedback monomial \(v_1\), then all upstream copy-row variations have
zero normal class if and only if \(\eta_F=0\), equivalently
\(F\in I_K^2\). In general, the order of \(\eta_F\) in the
\(u\)-adic filtration bounds how far copy-row feedback can reach into
each normal residue block.
\end{theorem}
\begin{proof}
The invertible Jacobian makes \([C_i]\) a basis of \(I_K/I_K^2\).
Taylor expansion along \(\Gamma\) gives
\[
d_xF|_\Gamma=\nabla_xF(z)J^{-1}d_xC|_\Gamma,
\]
proving \eqref{eq:conormal-symbol}. Linearizing the copy equations yields
\(\delta x=-J^{-1}(\delta C)|_\Gamma\); hence their effect on the
remaining upstream equation is
\(\delta F-\nabla_xF(z)J^{-1}\delta C\).
Dividing by the unit \(h\) identifies its class with the standard
presentation \(u^d=0\). Any downstream-row change alters the
substitution \(u=v^m\), but its contribution to the upstream relation
is multiplied by
\((u^dh(u))'\in(u^{d-1})\). Projection to \(N_{i_0}\) kills it,
which proves \eqref{eq:conormal-payoff-map}.

If \(\eta_F=0\), every \(\lambda_i=0\) in \(K\), so copy-row changes
vanish normally. Conversely, if some \(\lambda_i\ne0\) in \(K\),
the legal change \(\delta C_i=v_1\) has class
\(-h^{-1}\lambda_i v\ne0\) in the \(Kv\)-summand. Finally,
multiplication by a copy-row restriction of \(u\)-order \(k\) places
its contribution in filtration degree at least
\(\operatorname{ord}_u(\lambda_i)+k\), which is the stated bound.
\end{proof}

\begin{proposition}
\label{prop:triangular}
Keep the upstream hypotheses of Theorem~\ref{thm:conormal}, with
\(C_i,F\) depending only on \(u,x\) at the reference payoff. Replace
the downstream clones by legal auxiliary rows
\(D_j(u,x,v,y)=0\), one for each component of \(y\), such that
\(D_y(0)\) is invertible. Let \(y=w(u,v)\) be their formal solution
after \(x=z(u)\). Assume the remaining closing row restricts to
\(a(u,v)(v^m-u)\) on this section, where \(a(0,0)\ne0\).
Then the central marked cover is \eqref{eq:central}. For arbitrary
legal first-order variations of all rows, the normal map is still
\eqref{eq:conormal-payoff-map}, with \(\delta C_i,\delta F\)
evaluated on \(x=z(u),y=w(u,v),u=v^m\). In particular,
variations of \(D_j\) and of the downstream closing row have zero
normal class.
\end{proposition}
\begin{proof}
The two invertible Jacobians solve first \(C=0\) for \(x=z(u)\),
then \(D=0\) for \(y=w(u,v)\). The two remaining central relations
are units times \(u^d\) and \(v^m-u\), which give the marked cover.
For a first-order perturbation, implicit differentiation of \(C\)
gives \(\delta x=-J^{-1}\delta C\) on the section. Its contribution
to the upstream relation is
\(\delta F-\nabla_xF(z)J^{-1}\delta C\), as in
Theorem~\ref{thm:conormal}. The perturbations of \(D\) and of the
downstream closing row change the eliminated closing relation.
After division by its unit \(a\), this is a first-order change in
the substitution \(u=v^m\); changes of \(a\) multiply the central
relation and disappear on its section. Dependence of the closing
row on \(x\) or \(y\) is included in this change. Its effect on the
upstream relation is divisible by
\((u^dh(u))'\in(u^{d-1})\), so it vanishes in
\(N_{i_0}=\bigoplus_{r=1}^{m-1}Kv^r\). Dividing by \(h\) and
projecting to the positive residues proves the formula.
\end{proof}

For a downstream section \(w(u,v)\) that mixes residues, the rank
is computed directly from \eqref{eq:conormal-payoff-map}. When each
monomial restricts to a single \(Kv^r\) summand, the rank splits by residue.

In the cloned downstream architecture, for any independently
parameterized monomial budget whose downstream
degree is at most \(m-1\), let \(U_{F,r}\subset K\) and
\(U_{i,r}\subset K\) be the spans of the upstream restrictions of
allowed degree-\(r\) monomials in \(F\) and \(C_i\), respectively.
Formula~\eqref{eq:conormal-payoff-map} gives the normal rank
\begin{equation}\label{eq:conormal-rank}
\rho=\sum_{r=1}^{m-1}
\dim_\C\left(U_{F,r}+\sum_{i=1}^d\lambda_i U_{i,r}\right).
\end{equation}
For a product closing row, all \(\lambda_i=0\) in \(K\), and this
reduces to the jet-span formula \eqref{eq:general-rank} for its
specified budget.

\subsection{Choosing the recipient of a feedback term}
Take \(d=3,m=2\) in the network of Section~\ref{sec:payoff-realization}.
The three upstream equations \(C_i=x_i-u\) set \(x_1=x_2=x_3=u\).
Keep their cyclic owners, all downstream equations, and the coefficient
of \(x_1x_2x_3\) fixed. Which homogeneous quadratic terms can the
owner of the remaining equation \(F\) add while preserving its
restriction \(F(u,u,u)=u^3\)? A multiaffine quadratic is a linear
combination of \(x_1x_2,x_1x_3,x_2x_3\). Its restriction vanishes
precisely when the three coefficients sum to zero. This gives the
entire two-parameter family of such reference rows,
\begin{equation}\label{eq:quadratic-reference}
 F_{p,q}=x_1x_2x_3+p x_1x_2+q x_1x_3-(p+q)x_2x_3 .
\end{equation}
Fix \((p,q)\) before varying any feedback coefficients. Include all
forward payoff terms allowed in Section~\ref{sec:payoff-realization}.
Write \(\mathcal P_F\) for the enlargement by a term \(b v_1\) in
\(F_{p,q}\), and \(\mathcal P_{F,i}\) for the further enlargement by
\(s v_1\) in \(C_i\), with \(b,s\) independent. Thus every
\(\mathcal P_{F,i}\) adds two parameters for the same downstream signal.

Here \(J=I\), \(h=1\), and \(K=\C[u]/(u^2)\). Differentiating
\eqref{eq:quadratic-reference} on the diagonal modulo \(u^2\) gives
\begin{equation}\label{eq:feedback-weights}
 (\lambda_1,\lambda_2,\lambda_3)=u(p+q,-q,-p).
\end{equation}
The normal space has basis \(v,uv\). The direct term in \(F_{p,q}\)
contributes \(v\), and the term in \(C_i\) contributes \(-\lambda_i v\)
by Theorem~\ref{thm:conormal}. All forward variations have zero
normal image. Hence \(\mathcal P_{F,i}\) has normal rank two except
on the line where \(\lambda_i=0\), where its rank is one. The three
lines are \(p+q=0,\ q=0,\ p=0\), respectively. Away from their union
every recipient attains rank two. At a nonzero point on any one line
exactly one recipient loses a direction; at the origin all three do.

\begin{proposition}
\label{prop:strict-copy-gain}
At \(p=0,\ q=\alpha\ne0\) the reference row is
\[
F=x_1x_2x_3+\alpha x_3(x_1-x_2),\qquad \alpha\ne0.
\]
Giving the second term to the owner of \(C_3\) or to the owner of
\(C_1\) gives, respectively,
\[
\rho_N(\mathcal P_{F,3})=1,\qquad
\rho_N(\mathcal P_{F,1})=2=\dim N_{i_0}.
\]
Their full Kodaira--Spencer ranks are four and five, respectively;
the second completed local payoff family is formally versal.
\end{proposition}
\begin{proof}
Equation~\eqref{eq:feedback-weights} gives normal classes
\(v,0,-\alpha uv\) for feedback in \(F,C_3,C_1\), respectively.
Thus the first budget has the same normal image as \(\mathcal P_F\);
the second spans the normal space. The forward image lies in the
three-dimensional kernel of \(T^1(A_0)\to N_{i_0}\).

For an explicit five-parameter slice, add \(a_0+a_1x_2+bv_1\) to
\(F\), add \(sv_1\) to \(C_1\), and add a constant \(c\) to \(H\).
Writing \(U=v^2+c\), direct elimination gives the monic relation
\[
P(v)=U^3-sU^2v-\alpha sUv+a_0+a_1U+bv.
\]
In the ordered basis \((1,u,u^2,v,uv)\) of \(T^1(A_0)\), the
Kodaira--Spencer matrix for \((a_0,a_1,c,b,s)\) is
\[
\operatorname{diag}(1,1,3,1,-\alpha).
\]
The first three columns span that kernel. Consequently
\(\mathcal P_F\) and \(\mathcal P_{F,3}\) have full rank four, and
\(\mathcal P_{F,1}\) has full rank five. The determinant of the slice
is \(-3\alpha\ne0\). The copy and downstream
equations eliminate globally, and \(P\) is monic of degree six, so
this slice is finite free of rank six. Centering its \(v^5\)
coefficient by translation gives a map to the centered-monic hull;
the displayed tangent matrix makes this map a formal isomorphism at
the origin. This proves local versality.
\end{proof}

\begin{corollary}
\label{cor:real-configurations}
Fix \(d,m\geq2\) and \(D=dm\). For every sufficiently small set of
\(D\) distinct real numbers \(\xi_j\) with mean zero, the canonical
payoff slice of Proposition~\ref{thm:main} admits small real parameters
for which the mixing probabilities of player \(v_0\) at the totally
mixed equilibria are exactly \(1/2+\xi_j\). All \(D\) equilibria
are regular.

Fix real \(\alpha\ne0\) in Proposition~\ref{prop:strict-copy-gain}.
Both five-parameter slices (second feedback in \(C_1\) or \(C_3\))
realize every such six-point configuration up to a common translation.
As a function of the centered sextic coefficients, the local inverse
to the \(C_1\) payoff map is real analytic. For \(C_3\) the real
inverse is continuous and one of its coordinates is a cube root.
\end{corollary}
\begin{proof}
For the canonical slice, apply the polynomial inverse of
Proposition~\ref{thm:main} to \(P(w)=\prod_j(w-\xi_j)\).
The inverse uses real arithmetic and sends \(w^D\) to the reference
payoff. At each root the copy equations give \(v_r=\xi_j\) and
\(u_i=g(\xi_j)\) for every downstream and upstream player,
respectively (including \(v_0,u_0\)). These coordinates tend uniformly
to zero with \(\max_j|\xi_j|\), so all reconstructed probabilities
lie in \((0,1)\).

For the two seven-player slices write \(\beta=\alpha\) for \(C_1\)
and \(\beta=0\) for \(C_3\). Moving \(sv_1\) from \(C_1\) to
\(C_3\) gives \(x_1=x_2=U,\ x_3=U-sv\). The two sextics are
\(P_\beta(v)=U^3-sU^2v-\beta sUv+a_0+a_1U+bv\), \(U=v^2+c\).
Their roots have mean \(s/6\). Write
\(P_\beta(w+s/6)=w^6+\sum_{k=0}^4 h_k w^k\). Expansion gives
\[
 h_3=-\beta s-\tfrac{5}{27}s^3,\qquad
 h_4=3c-\tfrac{5}{12}s^2 .
\]
Given the target coefficients, recover \(s\) from \(h_3\). For
\(\beta=\alpha\) the derivative at zero is \(-\alpha\), so the real
analytic inverse function theorem applies. For \(\beta=0\) the unique
real solution is \(s=\sqrt[3]{-27h_3/5}\). Next \(h_4\) determines
\(c\). With these fixed, the three polynomials multiplying \(a_1,b,a_0\)
are \((w+s/6)^2+c,\ w+s/6,\ 1\). Comparing \(h_2,h_1,h_0\)
in turn determines \(a_1,b,a_0\), with unit coefficient at each step.
Both inverses send the origin to zero. For the target
\(\prod_j(w-\xi_j)\), the original centered player coordinates are
\(v_r=\xi_j+s/6\), and the upstream coordinates are \(U\) or \(U-sv_r\).
All tend to zero with the target, hence define interior strategies.
In all three slices elimination expresses every other coordinate
uniquely in terms of \(v_0\) using equations with unit pivots.
The roots listed exhaust the totally mixed solutions, and simplicity
of each root makes the indifference Jacobian nonsingular there.
\end{proof}

The distinction can be measured in the player's original probability
coordinate. For six probabilities \(y_j\) with mean \(\bar y\),
Newton's identities give
\(\sum_j(y_j-\bar y)^3=-3h_3=3\beta s+5s^3/9\).
For a prescribed small third centered sum \(M\), the required feedback
near zero is \(s=M/(3\alpha)+O(M^3)\) at \(C_1\) and
\(s=\sqrt[3]{9M/5}\) at \(C_3\).

\begin{proposition}
\label{prop:payoff-germs}
Write \(X=(h_4,h_2,h_1,h_0)\) and take \(h_3\) as the last target
coordinate. Up to analytic changes of source and target coordinates
at the reference game, the five-parameter maps in
Corollary~\ref{cor:real-configurations} are
\[
 C_1:\ (X,s)\longmapsto (X,s),\qquad
 C_3:\ (X,s)\longmapsto (X,s^3).
\]
Their complex local degrees are one and three, respectively. The
second has ramification index three along \(s=0\).

In the \(C_3\) slice, fix \(q=\alpha\) and also allow \(p\) in
\eqref{eq:quadratic-reference} to vary. The six-parameter map then
has local form
\[
 (X,p',s)\longmapsto (X,p's),\qquad p'=p-\tfrac{5}{27}s^2 .
\]
The differential at the origin still has rank four.
\end{proposition}
\begin{proof}
At fixed \(s\), the coefficient comparisons in
Corollary~\ref{cor:real-configurations} recover \(c,a_1,b,a_0\) from
\(X\) by triangular substitution with diagonal \(3,1,1,1\).
Hence \((X,s)\) are source coordinates over both \(\mathbb R\) and
\(\mathbb C\). The last component is \(-\beta s-5s^3/27\).
For \(C_1\) it is a source coordinate since \(\beta=\alpha\ne0\).
For \(C_3\), scaling the last target coordinate gives \(s^3\).
The central fibers of the two complex map germs have local algebras
\(\mathbb C\) and \(\mathbb C[s]/(s^3)\), which give the stated degrees.

The extra forward direction in \(F\) is \(p x_2(x_1-x_3)\).
On \(C_3\) feedback, \(x_1=x_2=U,\ x_3=U-sv\), so it adds \(psUv\)
to the sextic. After centering, \(h_3=ps-5s^3/27\) and
\(h_4=3c-5s^2/12\). The same triangular substitutions at fixed
\((p,s)\) give coordinates \((X,p,s)\). The displayed change to
\(p'\) is invertible and puts \(h_3\) in product form.
\end{proof}

For a real coefficient target \((X,h_3)=(X,\varepsilon)\), the product
equation gives \(\max(|p'|,|s|)\geq\sqrt{|\varepsilon|}\).
Equality is attained by \(s=\sqrt{|\varepsilon|}\) and
\(p'=\operatorname{sgn}(\varepsilon)\sqrt{|\varepsilon|}\).
The inverse coordinate change has bounded derivative near the origin,
so all six original payoff increments are
\(O(\|X\|+\sqrt{|\varepsilon|})\) for this choice. The square-root
scale measures the joint size of the two controls for \(h_3\) in
the enlarged slice. On its subslice \(p=0\), the same coefficient requires
\(|s|=(27|\varepsilon|/5)^{1/3}\). Both slices use the same feedback edge.

\subsection{Implicit-copy reference games}
Retain the players \(u_0,\ldots,u_d,v_0,\ldots,v_m\), the upstream closing row
\(F=\prod_{i=1}^d u_i\) owned by \(u_0\), downstream copy rows
\(V_r=v_r-v_0\) owned by \(v_{\sigma_m(r)}\), and
\(H=\prod_{r=1}^m v_r-u_0\) owned by \(v_0\). Replace the upstream
copy rows by multiaffine polynomials \(C_i\), owned by
\(u_{\sigma_d(i)}\), in upstream variables only and omitting their
owners. Assume that \(C_i(0)=0\), the Jacobian with respect to
\(u_1,\ldots,u_d\) is invertible at the origin, and their unique formal
solutions satisfy
\[
u_i=z_i(u_0),\qquad z_i(u)=c_i u+O(u^2),\qquad c_i\ne0.
\]
Every row is a legal binary payoff difference by multilinear
interpolation. Write \(u=u_0\), \(D=dm\), and
\[
h(u)=\prod_{i=1}^d\frac{z_i(u)}u\in\C[[u]]^\times,
\qquad K=\C[u]/(u^{d-1}),
\]
\[
W_s(z)=\operatorname{span}_{\C}
\left\{\prod_{i\in E}z_i\bmod u^{d-1}: |E|\le s\right\}
\subset K.
\]
The empty product is one.

\begin{theorem}\label{thm:jet-span}
Under the preceding hypotheses, the completed central equilibrium
algebra has the marked tower
\[
B_0=\C[u]/(u^d)\ \lhook\joinrel\longrightarrow\
A_0=\C[u,v]/(u^d,v^m-u).
\]
All first-order variations outside the upstream closing row map to
zero in its cover-normal space
\(N_{i_0}=\bigoplus_{r=1}^{m-1}Kv^r\). Variations in the upstream and
downstream closing rows already span the \(d+m-2\) cover-preserving
directions.

Choose a set \(Q\) of \(q\le m-1\) downstream copies. Add every legal
squarefree closing-row monomial whose downstream factors form a
nonempty subset of \(Q\) and whose total opponent degree is at most
\(R\). Keep all forward payoff directions;
arbitrary legal changes in other rows are permitted. In the completed
local family the first-order normal rank is
\begin{equation}\label{eq:general-rank}
\rho_{q,R}(z)=
\sum_{r=1}^{\min(q,R)}\dim_\C W_{R-r}(z),
\end{equation}
and the full Kodaira--Spencer rank is \(d+m-2+\rho_{q,R}(z)\).
For \(q\le m-1\), local formal versality holds precisely when
\[
q=m-1,\quad R\ge m-1,\quad\text{and}\quad W_{R-m+1}(z)=K.
\]
Consequently the sharp feedback degree at full visibility is
\[
R_{\min}=m-1+\min\{s:W_s(z)=K\}\le d+m-3.
\]
\end{theorem}

\begin{proof}
The copy Jacobian gives formal elimination of \(u_1,\ldots,u_d\).
The remaining equations are \(u^dh(u)=0\) and \(v^m-u=0\).
Because \(h\) is a unit, they give the stated marked cover.
For a closing-row variation \(\delta F\), division by \(h\) sends
its normal class to \(h^{-1}\delta F\). Varying \(C_i\) changes the
substituted product \(F\) by a multiple of
\(\prod_{j\ne i}z_j\), hence by a multiple of \(u^{d-1}\).
Varying any downstream copy row or \(H\) changes the substitution
\(u=v^m\); its effect on the upstream relation is again divisible
by \(u^{d-1}\). The quotient to \(N_{i_0}\) kills all these classes,
even when the perturbing row reads additional legal opponents.

For \(0\le j\le d-2\), the upstream closing-row monomial
\(\prod_{i=1}^j u_i\) restricts to a nonzero multiple of \(u^j\)
plus higher powers.
They span the upstream \(d-1\) tangent directions. Downstream
closing-row monomials \(\prod_{r=1}^s v_r\), \(0\le s\le m-2\),
give the remaining \(m-1\) tail directions
\(u^{d-1}v^r\), \(0\le r\le m-2\). Together these form
\(\ker(T^1(A_0)\to N_{i_0})\) by
Proposition~\ref{prop:obstruction}.

A feedback term using \(r\) chosen downstream copies and at most
\(R-r\) upstream copies restricts to
\(h^{-1}(\prod_{i\in E}z_i)v^r\) in \(N_{i_0}\).
For \(r\le q<m\), different \(r\) occupy distinct free
\(K\)-summands. Multiplication by the common unit \(h^{-1}\)
does not change rank, proving \eqref{eq:general-rank}.
The spaces \(W_s\) are nested. Therefore surjectivity in every
summand is equivalent to visibility of \(r=m-1\) and
\(W_{R-m+1}=K\). Products of any \(s\le d-2\) distinct
marked functions start with a nonzero multiple of \(u^s\);
choosing nested subsets gives a triangular basis through degree
\(d-2\), so \(W_{d-2}=K\).

Finally, the copy Jacobian and the downstream copy Jacobian remain
units in the completed payoff family. Formal implicit elimination
followed by Weierstrass preparation gives a locally finite free
rank-\(D\) quotient and a map to the centered-monic deformation
hull. When the displayed tangent rank is \(D-1\), the formal
inverse-function theorem makes that map formally smooth. Conversely,
formal versality requires tangent surjectivity.
\end{proof}

\begin{proposition}
\label{prop:general-cokernel}
Let the copy rows vary over a parameter algebra \(S\), with an
invertible copy Jacobian and all \(c_i\) units, so that
\(z_i\in S[[u]]\) and \(h\in S[[u]]^\times\).
For the same feedback budget, let \(M_s(z)\) be the matrix whose
columns in \(K_S=S[u]/(u^{d-1})\) are all squarefree products of
at most \(s\) marked functions. Then, after a unit change of target
basis, the coherent missing-direction module is
\[
\mathcal C_{q,R}\cong
\bigoplus_{r=1}^{\min(q,R)}\operatorname{coker}M_{R-r}(z)
\ \oplus\
\bigoplus_{r=\min(q,R)+1}^{m-1}K_S.
\]
In particular, for \(q=m-1\) and \(R\ge m-1\),
\begin{equation}\label{eq:general-fitting}
\Fitt_0(\mathcal C_{m-1,R})
=\prod_{r=1}^{m-1} I_{d-1}(M_{R-r}(z)).
\end{equation}
The construction and these ideals are preserved by simultaneous
transport of the marked functions, legal budget, and target basis.
\end{proposition}
\begin{proof}
The proof of Theorem~\ref{thm:jet-span} works over \(S\):
implicit elimination gives the same normal bundle and the common
unit \(h^{-1}\). The \(v^r\)-summands are independent before taking
fibers, so the payoff matrix is block diagonal after removing
duplicate columns. Its cokernel is the displayed direct sum.
The direct-sum rule for zeroth Fitting ideals
\cite[Tag 07ZA]{StacksProject} gives \eqref{eq:general-fitting}.
\end{proof}

\subsection{A nonrational copy family}
For \(d\ge3\), fix \(\mu\ne0\) and take
\begin{equation}\label{eq:implicit-copies}
C_i=(1+\lambda_i u_0)u_i-u_0
    -\mu u_0u_i u_{\sigma_d^2(i)},
\qquad \operatorname{owner}(C_i)=u_{\sigma_d(i)}.
\end{equation}
The three variables in the last monomial are distinct from the
owner; the rows are multiaffine. The copy Jacobian at the origin is
the identity. Their formal solutions satisfy
\begin{equation}\label{eq:implicit-jets}
z_i(u)=u-\lambda_i u^2+(\lambda_i^2+\mu)u^3
\pmod{u^4}.
\end{equation}
On the torus where all \(\lambda_i\mu\ne0\), every reference row has
the same nonzero monomial support and the same ownership graph.
Write \(S=\C[\lambda_1^{\pm1},\ldots,\lambda_d^{\pm1},
\mu^{\pm1}]\). Over \(S\), implicit elimination gives
\(S[[u,v]]/(u^d,v^m-u)\); thus the completed central marked cover
is constant.

Take \(d=5,m=3,q=2,R=3,\mu=1\). If all
\(\lambda_i=1\), uniqueness and cyclic symmetry make all marked
functions equal to the solution \(z\) of
\[
uz^2-(1+u)z+u=0.
\]
Its discriminant \(1+2u-3u^2=(1-u)(1+3u)\) is not a square
in \(\C(u)\), so \(z\) is not rational. Here
\(\dim W_1=2\), \(\dim W_2=3\), and
\(\rho_{2,3}=5\). At
\(\lambda=(1,2,1,1,1)\), the two jet ranks are three and
four, giving \(\rho_{2,3}=7\). At
\(\lambda=(1,2,3,1,1)\), the three columns
\((1,-\lambda_i,\lambda_i^2+1)^t\) for the distinct values
have nonzero Vandermonde determinant. Hence \(W_1=K\),
\(W_2=K\), and \(\rho_{2,3}=8\). The same support and marked
cover thus give different legal ranks within an implicit,
nonrational-copy architecture.

For this \(d=5,m=3\) family, the \(\mu\)-term adds the same
constant to the cubic coefficient of every \(z_i\).
Elementary target row operations remove it from both
\(M_1\) and \(M_2\); products \(z_i z_j\) have cubic
coefficient \(-(\lambda_i+\lambda_j)\).
Therefore the Fitting calculation in
Proposition~\ref{prop:thickening} also gives
\(\Fitt_0(\mathcal C_{2,3})=I_3(V)\mathfrak d\)
on the fixed-support torus, where \(V\) has columns
\((1,\lambda_i,\lambda_i^2)^t\) and
\(\mathfrak d=(\lambda_i-\lambda_1)_{i=2}^5\).

\section{Exact fixed-support ranks and a Fitting scheme}\label{sec:strata}
The general jet criterion becomes a closed formula when the marked
functions have one controlled pole each. Keep the owners in
\eqref{eq:owned} and replace only the
upstream copies at the reference payoff by
\[
 C_i=(1+\lambda_i u_0)u_i-u_0,\qquad 1\leq i\leq d.
\]
Keep $F=\prod_i u_i$, the downstream copies and
$H=\prod_r v_r-u_0$. Put $\Lambda=\A^d_{\boldsymbol\lambda}$ and
$h(u)=\prod_i(1+\lambda_i u)$. On $(\C^*)^d$, even the nonzero monomial
supports and ownership graph are fixed.

\begin{proposition}\label{prop:isotrivial}
The whole raw equilibrium algebra over $\Lambda$ is
$\mathcal O_\Lambda[u,v]/(u^d,v^m-u)$, with the same marked cover and
\[
 u_i=\frac{u}{1+\lambda_i u},\qquad v_r=v.
\]
Its normal payoff map sends a closing-row variation $\delta F$ to
$h(u)\delta F$ in $N_{i_0}$; all other rows have zero normal image.
The full forward payoff directions supply the kernel of the normal quotient.
\end{proposition}
\begin{proof}
Multiplying the copy equations gives $u_0^d=h(u_0)F=0$.
Thus each denominator is a unit with finite polynomial inverse;
complete ideal elimination gives the asserted algebra, globally over
$\Lambda$. In the canonical relation $v^D=0$, raw Jacobian row classes
map as
\[
 e_F\mapsto h(u),\qquad e_{C_i}\mapsto-u^{d-1},\qquad
 e_H\mapsto du^{d-1},\qquad e_{V_r}\mapsto0.
\]
The copy columns and the $u_0,v_r$ columns give these relations; the
$v_0$ column imposes $v^{D-1}=0$ with a unit multiplier.
The non-$F$ classes lie in the tail killed by the normal quotient.
Unit-copy elimination and $H_u=-1$ give the forward cover normalization
as in Theorem~\ref{thm:full}. The forward classes span its entire kernel:
a product of $k$ upstream copies, multiplied by $h$, starts with $u^k$
with coefficient one, and downstream closing terms span the remaining tail.
\end{proof}

Let $B'=\C[u]/u^{d-1}$. The normal module decomposes as
$N_{i_0}=\bigoplus_{r=1}^{m-1}B'v^r$.
For $s\geq0$ let $W_s$ be the span in $B'$ of squarefree products of at
most $s$ of the marked functions $z_i=u/(1+\lambda_i u)$, including one.

\begin{lemma}\label{lem:poles}
If $n_a$ is the multiplicity of each distinct value $a$ among the
$\lambda_i$, then
\[
 \dim W_s=\min\left\{d-1,\ 1+\sum_a\min(s,n_a)\right\}.
\]
More precisely, with $p_a=-1/a$ on $\mathbf P^1_u$, $p_0=\infty$, and
$D_s=\sum_a\min(s,n_a)[p_a]$, this is the rank of restriction
$H^0(\mathbf P^1,\mathcal O(D_s))\to\C[u]/u^{d-1}$.
\end{lemma}
\begin{proof}
Every product has the stated pole bounds. Products within an equal-value
group give $z_a^k$, $1\leq k\leq\min(s,n_a)$. Their principal parts are
triangular in pole order with nonzero leading coefficients; at $a=0$
they give polynomial powers. Together with one they span all rational
functions with divisor bound $D_s$, by partial fractions.
None of these poles is at zero. The restriction sequence has kernel
$\mathcal O(D_s-(d-1)[0])$. On $\mathbf P^1$, the dimensions of the two
spaces of sections are $1+\deg D_s$ and
$\max\{0,\deg D_s-d+2\}$, giving the formula \cite[Tag 01XS]{StacksProject}.
In particular the jet map is onto exactly when $\deg D_s\geq d-2$.
\end{proof}

Thus colliding copy coefficients cap the available pole orders and can
reduce the distinguishable jets. The divisor degree is constant on a
fixed multiplicity stratum, but can fall across its boundary.

\begin{theorem}
\label{thm:strata}
Retain every forward payoff direction, choose a visible set \(Q\) of
$0\leq q\leq m-1$ downstream clones, and allow every closing-row
feedback monomial whose downstream factors form a nonempty subset
of \(Q\) and whose new opponent degree is at most $R$.
Other rows may have arbitrary legal
feedback. The exact normal-image rank at $\lambda$ is
\[
 \rho_{q,R}(\lambda)=
 \sum_{r=1}^{\min(q,R)}
 \min\left\{d-1,\ 1+\sum_a\min(R-r,n_a)\right\}.
\]
The full Kodaira--Spencer rank is $d+m-2+\rho_{q,R}$.
Minimal visibility is $m-1$. At that visibility, put
\[
 s_* =\min\left\{s\geq0:\sum_a\min(s,n_a)\geq d-2\right\}.
\]
Then the sharp new-feedback degree is $R_{\min}=m-1+s_*$.
All equal values give $R_{\min}=d+m-3$; for $d\geq3$, at least $d-2$
distinct values give $R_{\min}=m$.
\end{theorem}
\begin{proof}
Theorem~\ref{thm:jet-span} gives the normal rank as
\(\sum_{r=1}^{\min(q,R)}\dim W_{R-r}\); the common unit factor
\(h=\prod_i(1+\lambda_i u)\) does not affect rank.
Lemma~\ref{lem:poles} evaluates every summand and gives the displayed
formula. Smaller visibility misses the \(v^{m-1}\) normal summand.
At \(q=m-1\) that last summand has the smallest pole budget, so its
surjectivity is exactly the condition defining \(s_*\).
Formal local versality and its necessity follow from the final
part of Theorem~\ref{thm:jet-span}.
\end{proof}

\subsection{A coherent module of missing directions}
The finite set of closing feedback monomials gives a free bundle
$\mathcal E_{q,R}$ on $\Lambda$. Evaluation of the marked player
functions and row classes defines a polynomial map
\[
 \kappa_{q,R}:\mathcal E_{q,R}\longrightarrow
 \mathcal N=N_{i_0}\otimes_\C\mathcal O_\Lambda,
 \qquad \mathcal C_{q,R}=\coker\kappa_{q,R}.
\]
Its residue-field fiber is exactly the space of missing normal directions,
by right exactness. The ideal $\Fitt_0(\mathcal C_{q,R})$
is the maximal-minor rank-failure ideal, compatible with base change
\cite[Tags 07Z8 and 07ZA]{StacksProject}.

\paragraph{Diagonal components of a residue block.}
Write \(S=\C[\lambda_1,\ldots,\lambda_d]\) and \(J_s=I_{d-1}(M_s)\)
for the block ideal in \eqref{eq:general-fitting}. For a partition
\(\pi\) of \(\{1,\ldots,d\}\), let \(\mathfrak p_\pi\) be the prime
ideal generated by \(\lambda_i-\lambda_j\) for pairs in the same
block. Then
\[
 \sqrt{J_s}=
 \bigcap_{\pi:\ \sum_{B\in\pi}\min(s,|B|)<d-2}\mathfrak p_\pi ,
\]
with empty intersection \(S\). Indeed, at a point whose equal
coordinates form the blocks of \(\pi\), Lemma~\ref{lem:poles} says
that \(M_s\) fails to have full row rank precisely under this inequality.
Merging blocks can only decrease the sum, so the entire diagonal
\(V(\mathfrak p_\pi)\) satisfies the rank condition. The
Nullstellensatz gives the intersection, and the partitions maximal
under refinement among those satisfying the inequality index its
irreducible components.

When \(s=1\) the radical determines the whole ideal. For \(d\ge4\),
pivot on the constant column of \(M_1\). The coefficients of \(u\)
through \(u^{d-2}\) in \(z_i\) are \(1,-\lambda_i,\ldots,
(-\lambda_i)^{d-3}\). Up to row signs the remaining matrix is an
ordinary \((d-2)\)-row Vandermonde matrix, whose maximal-minor ideal
is radical \cite[Theorem~1.1]{WatanabeYanagawa}. Thus \(J_1\)
defines the reduced union of diagonals with at most \(d-3\)
distinct coordinates. For \(d=2,3\) the constant pivot, together
with the coefficient of \(u\) when \(d=3\), gives \(J_1=S\).

\begin{example}\label{ex:diagonal}
For $d=4,m=2,q=1,R=2$, divide the target by the unit $h$.
The legal terms $v_1,u_1v_1,\ldots,u_4v_1$ have matrix
\[
 \begin{pmatrix}
 1&0&0&0&0\\0&1&1&1&1\\0&-\lambda_1&-\lambda_2&-\lambda_3&-\lambda_4
 \end{pmatrix}
\]
in the normal basis $v,uv,u^2v$. Unit pivots give
$\mathcal C_{1,2}=\mathcal O_\Lambda/\mathfrak d$, where
$\mathfrak d=(\lambda_2-\lambda_1,\lambda_3-\lambda_1,\lambda_4-\lambda_1)$.
Its Fitting scheme is the reduced small diagonal.
The references $(1,1,1,1)$ and $(1,2,1,1)$ have identical monomial supports,
marked covers and leading player orders; their thresholds are three and
two respectively. Higher player jets determine the difference.
\end{example}

After unit operations the image sheaf is $\mathcal O^2\oplus\mathfrak d$.
On the diagonal its fiber has dimension five and maps to a
two-dimensional subspace of the normal bundle. The cokernel fiber
there has dimension one.

\subsection{Overlapping feedback failures and scheme structure}\label{sec:fitting}
A rank-failure set can hide how independent normal summands fail together.
The next example makes this explicit while keeping the central cover fixed.

\begin{proposition}\label{prop:thickening}
Take $d=5,m=3,q=2,R=3$ in the rational-copy family. Let
$\mathcal S=\C[\lambda_1,\ldots,\lambda_5]$,
$\mathfrak d=(\lambda_2-\lambda_1,\ldots,\lambda_5-\lambda_1)$,
and let $V$ have columns $(1,\lambda_i,\lambda_i^2)^t$.
Put $I=I_3(V)$. Then
\[
 \mathcal C_{2,3}\cong\coker V\oplus\mathcal S/\mathfrak d,
 \qquad\Fitt_0(\mathcal C_{2,3})=I\mathfrak d.
\]
The reduced Fitting scheme is the classical arrangement of fifteen
linear planes with at most two distinct $\lambda$ values. Its nilradical
is square-zero and, as a module on the small diagonal, is
\[
 I/(I\mathfrak d)\cong(\mathcal S/\mathfrak d)^6.
\]
\end{proposition}
\begin{proof}
After the unit $h$ is removed, the $v$ and $v^2$ residue blocks use
$W_2$ and $W_1$. Duplicate columns from the two individual downstream
choices can be subtracted away. The $W_1$ columns are one and
$z_i=u-\lambda_i u^2+\lambda_i^2u^3$; a constant pivot and row sign
change leave $V$.

The $W_2$ block also has $z_i z_j=u^2-(\lambda_i+\lambda_j)u^3$.
Pivot on $1,z_1,z_1z_2$. Its remaining row contains
$(\lambda_i-\lambda_1)(\lambda_i-\lambda_2)$ and
$\lambda_1+\lambda_2-\lambda_i-\lambda_j$.
Differences of the latter with a common index generate $\mathfrak d$,
and every entry belongs to that ideal. Thus its cokernel is
$\mathcal S/\mathfrak d$. The direct-sum Fitting rule gives the product.

The radicality and arrangement description of $I$ are existing
Vandermonde theory \cite[Theorem 1.1 and Proposition 2.1]{WatanabeYanagawa}.
Since $I\subset\mathfrak d$, the nilradical is $I/(I\mathfrak d)$
and has square zero. Put $\delta_i=\lambda_i-\lambda_1$ for $i=2,\ldots,5$.
Unit reduction of $V$ gives columns $(\delta_i,\delta_i^2)^t$.
Its six minors $\delta_i\delta_j(\delta_j-\delta_i)$ generate $I$ and
are independent cubic forms, each with its own pair of monomials.
The ideal $\mathfrak d I$ has $\delta$-degree at least four; these minors
therefore give a free basis of $I/(\mathfrak d I)$ over
$\C[\lambda_1]=\mathcal S/\mathfrak d$.
\end{proof}

The missing-direction dimensions are zero at three or more distinct
values, one at exactly two, and three on the small diagonal.
All three strata meet the nonzero coefficient torus, where the
central cover, graph and supports are constant. On the small diagonal
both residue blocks lose rank. Their two Fitting ideals contribute
the product \(I\mathfrak d\), which records this simultaneous failure
on the reference-payoff base.

\section{Outlook}\label{sec:outlook}

For the rational copies the pole count determines the reduced
support of every block ideal \(J_s=I_{d-1}(M_s)\). For \(d=6\) and
\(s=2\) it gives six planes, each defined by equality of five
coordinates. Does \(J_2\) have an embedded component along their
common diagonal? More generally, a primary decomposition for \(s=2\)
and varying \(d\) would also give the generic multiplicity of each
component. The distinction between a single block and their product matters already
in Proposition~\ref{prop:thickening}, where both block ideals are
radical and their product has a square-zero nilradical.

Proposition~\ref{prop:payoff-germs} suggests a question already for
two blocks. Given a coefficient direction outside the differential
image, which jet of the payoff map first reaches it while the other
target coefficients are held fixed? In the seven-player slices the
answer changes from order three to order two when a single forward
payoff coefficient is freed.

A first case beyond two blocks is a chain of three marked algebras
\(A_1\hookrightarrow A_2\hookrightarrow A_3\), where
\(A_i=\C[t_i]/(t_i^{d_1\cdots d_i})\) and
\(t_{i-1}=t_i^{d_i}\) for \(i=2,3\). In the tangent space of the
total algebra, the images of deformations preserving the whole chain
or just \(A_2\hookrightarrow A_3\) give nested subspaces by forgetting
\(A_1\). What are the dimensions of the successive quotients, and
which of them can be reached by a payoff term linking adjacent blocks
or bypassing the middle block? This asks for both a deformation
calculation for the marked chain and an image calculation for specified
player equations. Example~\ref{ex:copyfeedback} also leaves open at
which finite order an initially invisible feedback first prevents a
lift of the intermediate algebra.

\section*{AI use statement}
The author used AI tools to help find relevant literature, check
mathematical derivations and calculations, and write and edit the
\LaTeX{} source.

\bibliographystyle{alpha}
\bibliography{references}
\end{document}